\documentclass[11pt,a4paper,reqno]{amsart}
\usepackage[T1]{fontenc}
\usepackage[utf8]{inputenc}
\usepackage{lmodern}
\usepackage{amsmath,amssymb,mathtools}
\usepackage[hmargin=28mm,vmargin=27mm,headheight=14pt,headsep=13pt]{geometry}
\usepackage{microtype}
\DeclareMicrotypeSet[expansion]{textonly}{encoding=T1,family=lmr}
\UseMicrotypeSet[expansion]{textonly}
\usepackage{xcolor}
\definecolor{ink}{rgb}{0.08,0.22,0.34}
\usepackage[unicode,bookmarksopen=true,bookmarksnumbered=true,
 colorlinks=true,linkcolor=ink,citecolor=ink,urlcolor=ink]{hyperref}
\hypersetup{pdftitle={Kolmogorov widths and power series representations for entire functions with rapid decay on strips},pdfauthor={Wiesław Śliwa},pdfsubject={Functional analysis and approximation theory}}
\usepackage{bookmark}
\newtheorem{theorem}{Theorem}[section]
\newtheorem{lemma}[theorem]{Lemma}
\newtheorem{proposition}[theorem]{Proposition}
\newtheorem{corollary}[theorem]{Corollary}
\theoremstyle{definition}
\newtheorem{example}[theorem]{Example}
\numberwithin{equation}{section}
\newcommand{\C}{\mathbb C}
\newcommand{\R}{\mathbb R}
\newcommand{\N}{\mathbb N}
\newcommand{\Z}{\mathbb Z}
\newcommand{\E}{E_\omega}
\newcommand{\Ainfty}{(A)_\infty}
\newcommand{\DN}{\mathrm{(DN)}}
\newcommand{\Om}{(\Omega)}
\newcommand{\La}{\Lambda_\infty}
\newcommand{\bw}{\beta_\omega}
\newcommand{\norm}[1]{\lVert#1\rVert}
\newcommand{\dist}{\operatorname{dist}}
\newcommand{\sech}{\operatorname{sech}}
\newcommand{\doi}[1]{\href{https://doi.org/#1}{\nolinkurl{https://doi.org/#1}}}
\allowdisplaybreaks[2]
\begin{document}
\title[Widths and power series representations on strips]{Kolmogorov widths and power series representations for entire functions with rapid decay on strips}
\author[W. \'Sliwa]{Wies\l aw \'Sliwa}
\thanks{Institute of Mathematics, University of Rzesz\'ow, 35-310 Rzesz\'ow, Poland.}
\thanks{Corresponding author: \href{mailto:wsliwa@ur.edu.pl}{wsliwa@ur.edu.pl}.\quad
ORCID: \href{https://orcid.org/0000-0003-1552-7385}{0000-0003-1552-7385}.}
\date{}
\begin{abstract}
Let $\omega\colon[0,\infty)\to[0,\infty)$ be continuous and strictly
increasing, with $\omega(0)=0$ and $\log t=o(\omega(t))$. Suppose
that the space $\E$ of entire functions with rapid decay on horizontal
strips relative to $\omega$ is nonzero. Let $U_{p,a}$ be its unit ball
for the supremum norm on $|\Im z|<p$ with weight $e^{a\omega(|\Re z|)}$,
using the real axis for $p=0$. For fixed $0\le p<q$ and $0\le a<b$
we prove that the Kolmogorov widths satisfy
\[
 -\log d_n(U_{q,b},U_{p,a})\sim
 (b-a)N^{-1}\!\left(\frac{q-p}{b-a}\,n\right),
 \qquad N(s)=\frac2\pi\int_0^s\omega^{-1}(u)\,du .
\]
The same logarithmic asymptotic holds for linear and Gelfand widths
and for optimal deterministic recovery from $n$ exact function values
on the real axis. Linear reconstruction from real nodes separated by
at least $1/n$ attains this rate even for $p>0$. Adaptive sampling
and nonlinear reconstruction do not improve the leading term.

We also prove that $\E$ has property $\Om$ if and only if $\omega$
satisfies $\Ainfty$, meaning that for each $\mu>0$ there is $C_\mu>0$
such that $\omega(t+u)\le C_\mu e^{\mu u}(1+\omega(t))$ for all $t,u\ge0$.
This condition is equivalent to $\E\simeq\La((\omega^*(n))_n)$, where
$\omega^*$ is the inverse of $s\mapsto s\omega^{-1}(s)$. This identifies
the exponent sequence in the representation problem posed by Debrouwere.
When $\nu$ satisfies $\Ainfty$, the space $\E$ embeds into $E_\nu$
if and only if $\nu(t)\le C\omega(Ct)$ for some $C\ge1$ and all
sufficiently large $t$. Under this inequality, $\E$ is isomorphic
to a quotient of $E_\nu$, or equivalently to a complemented subspace
of $E_\nu$, if and only if $\omega$ also satisfies $\Ainfty$.
\end{abstract}
\maketitle

\section{Introduction and main results}

How accurately can one recover an entire function on a horizontal
strip from $n$ values on the real axis? For functions that decay
rapidly on strips, we show that linear recovery from suitably chosen
real samples achieves the same leading term in the logarithm of the
error as best approximation by an $n$-dimensional subspace. The
function that determines this rate also determines the diametral
dimension of the underlying Fr\'echet space. This connection allows
us to answer a question of Debrouwere about its representation
as a power series space.

Let $\omega\colon[0,\infty)\to[0,\infty)$ be continuous and strictly
increasing, with $\omega(0)=0$ and $\log t=o(\omega(t))$ as
$t\to\infty$. Write $W(x)=\omega(|x|)$ for $x\in\R$.
Put $V_p=\{z\in\C:|\Im z|<p\}$ for $p>0$ and $V_0=\R$.
For $p,a\ge0$ write
\[
 \norm f_{p,a}=\sup_{z\in V_p}|f(z)|e^{aW(\Re z)},\qquad
 \norm f_p=\norm f_{p,p}.
\]
We consider the Fr\'echet space
\[
 \E=\mathcal U_\omega(\C)
 =\{f\in\mathcal O(\C):\norm f_p<\infty\text{ for every }p>0\}.
\]
The norms $\norm{\cdot}_p$, $p\in\N=\{1,2,\ldots\}$, define its topology.
Set $U_{p,a}=\{f\in\E:\norm f_{p,a}\le1\}$ and
$U_p=U_{p,p}$. By continuity the bounds on $V_p$ for $p>0$ extend
to its boundary lines.

For a sequence $\beta=(\beta_n)_{n\ge1}$ of nonnegative numbers
tending to infinity, let
\[
 \La(\beta)=\{c\in\C^\N:\sup_{n\ge1}|c_n|e^{h\beta_n}<\infty
                              \text{ for every }h>0\}
\]
with its natural Fr\'echet topology. When computing widths we
arrange the exponents in nondecreasing order. A permutation induces
an isomorphism, and changing finitely many exponents preserves
the topology. The sequence relevant to $\E$ is
$\bw(n)$, where
\begin{equation}\label{beta}
 \bw(t)=\omega^*(t)=(u\mapsto u\omega^{-1}(u))^{-1}(t).
\end{equation}
The same scale occurs in Langenbruch's study of weighted spaces
of analytic germs \cite[(3.1) and Theorem~4.6]{L}.
Debrouwere \cite[Theorem~4.1]{D} proved that
$\E\simeq\La((\bw(n))_n)$ if $\omega$ satisfies the doubling
condition $\omega(2t)=O(\omega(t))$. Consider the weaker condition
$\Ainfty$, written here in the equivalent form of \cite[Lemma~2.1]{D},
\begin{equation}\label{A}
 \forall\mu>0\ \exists C_\mu>0\ \forall t,u\ge0\qquad
 \omega(t+u)\le C_\mu e^{\mu u}(1+\omega(t)).
\end{equation}
Debrouwere \cite[Theorem~3.11]{D} states that under $\Ainfty$
one has $\E\simeq\La(\beta)$ for some sequence $\beta$.
His Problem~4.11 asks whether one can take $\beta_n=\omega^*(n)$.
We answer this question affirmatively and prove that, for nonzero
$\E$, the existence of any such infinite type representation
implies $\Ainfty$. All embeddings are linear and topological, and all
isomorphisms are linear homeomorphisms.

The difficulty identified after \cite[Problem~4.11]{D} concerns
the diametral dimension. Under the assumption $\omega(t+1)=O(\omega(t))$,
Debrouwere \cite[Proposition~4.6]{D} proved that the right-hand side
of \eqref{delta} below is contained in $\Delta(\E)$. His proof of
the reverse inclusion in \cite[Proposition~4.9]{D} uses doubling
to apply the short-time Fourier transform. Direct estimates of the
Kolmogorov widths give both inclusions whenever $\E$ is nonzero,
together with a precise rate for each pair of norms.

For subsets $B,D$ of a linear space $X$ we use the convention
\[
 d_n(B,D)=\inf\{\delta>0:B\subset F+\delta D,\
                         F\subset X\text{ linear},\ \dim F\le n\}.
\]
Define
\begin{equation}\label{count}
 N(s)=\frac1\pi\int_\R (s-W(x))_+\,dx
     =\frac2\pi\int_0^s\omega^{-1}(u)\,du,\qquad
 \lambda_n=N^{-1}(n).
\end{equation}
Here $t_+=\max(t,0)$. The second identity follows by reversing the
order of integration.

\begin{theorem}\label{width}
Suppose $\E\ne\{0\}$. For every fixed $0\le p<q$ and $0\le a<b$,
\begin{equation}\label{asym}
 -\log d_n(U_{q,b},U_{p,a})\sim
        (b-a)N^{-1}\!\left(\frac{q-p}{b-a}\,n\right)
                                \qquad(n\to\infty).
\end{equation}
In particular, $-\log d_n(U_q,U_p)\sim(q-p)\lambda_n$.
The diametral dimension of $\E$ is
\begin{equation}\label{delta}
 \Delta(\E)=
 \{c\in\C^\N:\exists C,H>0\ \forall n\ge1\quad
                      |c_n|\le C e^{H\bw(n)}\}.
\end{equation}
\end{theorem}

The two differences $q-p$ and $b-a$ enter the proof in distinct
ways. On an interval where $W$ is close to $v$, the exponential
$e^{i\xi z}$ with angular frequency $\xi$ contributes $(q-p)|\xi|$
to the logarithmic decay, while the weight contributes approximately
$(b-a)v$. At the level $(b-a)s$ this gives the frequency range
$|\xi|\le (b-a)(s-v)_+/(q-p)$. For the lower estimate we localize
exponentials with these frequencies on the interval. For the upper
estimate we prescribe real zeros with the same density,
$(b-a)(s-v)_+/(\pi(q-p))$. Both counts lead to \eqref{count}.

The proof also gives \eqref{asym} for the linear and Gelfand widths
(Section~\ref{gelfand}). Corollary~\ref{sampling} shows that the same
logarithmic rate can be attained by linear reconstruction from values
at real nodes chosen in advance for each $n$, with mutual distances
at least $1/n$. Adaptive choice of the nodes and nonlinear
reconstruction do not improve the leading term.

For $p=0$, the linear sampling bound without the spacing requirement
also follows from Theorem~\ref{width} and the interpolation inequality
of Novak \cite[Proposition~1.2.5]{N} (see also Krieg and Ullrich
\cite[Theorem~3.9, (3.20)]{KU}). Indeed, $f\mapsto e^{aW}f|_{\R}$ embeds
$(\E,\norm{\cdot}_{0,a})$ isometrically into $C_0(\R)$. For any
$n$-dimensional approximating space, choose real nodes maximizing the
modulus of the interpolation determinant for a basis of its image.
By Cramer's rule each cardinal function has supremum norm at most one.
The resulting projection has norm at most $n$, so the error is at most
$n+1$ times the best approximation error. For $p>0$, the corresponding
inequality on $V_p$ would allow sampling throughout the strip.
Our construction uses only real nodes.

For $p=0$ and $\omega(t)=t$, the leading term in \eqref{asym} is
$\sqrt{\pi q(b-a)n}$. The same term occurs in $-\log E_n^{\min}$
for the optimal approximation error of a weighted Hardy class
on $V_q$. In Sugihara's setting \cite[p.~770]{S}, the error is
measured on $\R$ in the unweighted supremum norm, and linear
formulas may use derivatives at prescribed nodes in $V_q$.
For the weight $w(z)=\sech^\mu(\pi z/(4q))$, with the branch
positive on $\R$ and $\mu=4q(b-a)/\pi$, the assertion follows
from \cite[(5.1)]{S} by rescaling. See also Tanaka, Okayama and
Sugihara \cite[Theorems~2.3 and~3.3]{TOS18} with $d=\pi/2$ and
$n=2N$ after the change of variables $x=\tanh u$.

More generally, for an analytic weight
$w$ satisfying the hypotheses of \cite[Lemma~4.4]{S} on $V_q$ with
$\log|w(x)|=-(b-a)W(x)+O(1)$ on $\R$, optimizing the lower bound
\cite[(4.9)]{S} amounts, up to a bounded term in its logarithm,
to minimizing
\[
 \Phi(R)=\frac{\pi qn+(b-a)\int_{-R}^{R}W(x)\,dx}{2R}
                   \qquad(R>0).
\]
Indeed, $\Phi'(R)=\pi[(b-a)N(\omega(R))-qn]/(2R^2)$ by
\eqref{count}. Thus for $s=N^{-1}(qn/(b-a))$ the minimum is
attained at $R=\omega^{-1}(s)$ and equals $(b-a)s$.
For power weights, compare the heuristic calculation and the
conditional estimates in \cite[Sections~4.3 and~5]{TOS} with the
bounds discussed in \cite[Section~6]{HT}. For estimates of the associated continuous
and discrete energies see \cite{MT,TS}.

The distinction between sampling and widths matters for lower
bounds, since the approximating subspace in the definition of $d_n$
is arbitrary. For a probability measure $\sigma$ with compact support
in the unit disk, Fisher and Micchelli \cite{FM} expressed the
widths of the unit ball of $H^\infty$ in $L^1(\sigma)$ in terms of
finite Blaschke products (see \cite[Theorem~1]{P}). In \eqref{asym}
both balls belong to the same space of entire functions, and the
strip widths and the weight parameters vary independently.

We next characterize the weights for which $\E$ admits the power
series representation suggested by \eqref{delta}.

\begin{theorem}\label{structure}
For $\E\ne\{0\}$ the following conditions are equivalent.
\begin{enumerate}
\item[\rm (i)] The weight $\omega$ satisfies $\Ainfty$.
\item[\rm (ii)] $\E$ has property $\Om$.
\item[\rm (iii)] $\E\simeq\La((\bw(n))_{n\ge1})$.
\item[\rm (iv)] $\E$ is isomorphic to a power series space of infinite type.
\end{enumerate}
\end{theorem}

Debrouwere proved (i)$\Rightarrow$(ii) in \cite[Proposition~3.1]{D}.
For the converse we compare the norms of point evaluations with
one-sided exponential averages of $\omega$. For a characterization
of $\Om$ on strip-like domains of bounded height see Debrouwere
and Van Boxstael \cite{DVB}. For the representation
we use Theorem~\ref{width} and the criterion of Aytuna, Krone and
Terzio\u{g}lu \cite[Theorem~2.2]{AKT}. Our argument uses the
stability of the diametral dimension and is independent of
\cite[Theorem~3.10]{D}.

As an application, Theorem~\ref{emb} gives criteria for embeddings,
quotients and complemented embeddings. We derive a necessary
comparison of the weights from Gelfand widths for embeddings and
from Kolmogorov widths for quotients. Taylor coefficients at the
integers give the converse for embeddings whenever the weight of
the ambient space satisfies $\Ainfty$. Example~\ref{separation}
shows that even for spaces of equal diametral dimension an embedding
may exist although no complemented embedding does.

\section{Approximation on a fixed strip}\label{approx}

The nontriviality criterion of Debrouwere and Vindas
\cite[Theorem~7.2]{DV}, in the form recalled in \cite[Remark~2.3]{D},
says that $\E\ne\{0\}$ if and only if
\begin{equation}\label{subexp}
            \log(1+\omega(t))=o(t)\qquad(t\to\infty).
\end{equation}
Indeed, for increasing $\omega$ this is equivalent to the finiteness
of $\int_0^\infty \omega(t)e^{-bt}\,dt$ for every $b>0$. To deduce \eqref{subexp} from integrability, integrate over
$[t,t+1]$ and then let $b$ decrease to zero. Condition $\Ainfty$ implies \eqref{subexp}
by taking $t=0$ in \eqref{A}.

We assume \eqref{subexp} from now on. For $b>0$ denote by
$\mathcal U_\omega(V_b)$ the space of holomorphic functions $f$ on
$V_b$ such that
\[
           \sup_{z\in V_c}|f(z)|e^{hW(\Re z)}<\infty
                      \qquad(0<c<b,\ h>0).
\]
We will construct functions with the required estimates on one
strip and then pass to $\E$. The following approximation argument
uses only \eqref{subexp} and our standing assumptions on the weight.

\begin{lemma}\label{density}
For $b>0$, $f\in\mathcal U_\omega(V_{b+1})$ and $\varepsilon>0$ there
is a function $g\in\E$ with $\norm{g-f}_b<\varepsilon$.
\end{lemma}

\begin{proof}
With the Fourier transform
$\widehat f(\xi)=\int_\R f(x)e^{-2\pi i x\xi}\,dx$, put
\[
             F_T(z)=\int_{-T}^T\widehat f(\xi)e^{2\pi i z\xi}\,d\xi .
\]
Shifting the contour by $-i\,\operatorname{sgn}(\xi)(b+1/2)$ gives
$|\widehat f(\xi)|\le C_f e^{-2\pi(b+1/2)|\xi|}$.
The vertical integrals tend to zero and the shifted integral
converges absolutely since $e^{-W}$ is integrable.
By Fourier inversion on the real axis and analytic continuation,
\begin{equation}\label{Fourier}
 \sup_{V_b}|F_T-f|\le C_f' e^{-\pi T},\qquad
 \sup_{V_k}|F_T|\le C_f' e^{2\pi kT}\quad(k>0,\ T\ge1).
\end{equation}
For $f\in U_{b+1}$ the estimates are uniform, since we may take
$C_f=\int_\R e^{-(b+1)W(x)}\,dx$.

Fix $0<a<\pi/(2(b+2))$ and let
$\chi_\delta(z)=\exp(-\delta\cosh(az))$ for $\delta>0$.
On $V_{b+2}$ we have
\[
 |\chi_\delta(z)|\le
 \exp\big(-\delta\cos(a(b+2))\cosh(a\Re z)\big).
\]
Thus $\chi_\delta\in\mathcal U_\omega(V_{b+2})$ by \eqref{subexp}.
We have $\norm{(1-\chi_\delta)f}_b\to0$ as $\delta\downarrow0$,
by uniform convergence on compact rectangles and the bound for $f$
with weight $e^{(b+1)W}$ on $V_b$. For fixed $\delta$, \eqref{Fourier}
gives $\norm{\chi_\delta(F_T-f)}_b\to0$ as $T\to\infty$.
Consequently $f$ can be approximated in $\norm{\cdot}_b$ by functions
$\chi_\delta F_T\in\mathcal U_\omega(V_{b+2})$.

Starting with $f_0=f$, apply this step at $b+j$ to obtain
$f_{j+1}\in\mathcal U_\omega(V_{b+j+2})$ with
$\norm{f_{j+1}-f_j}_{b+j}<2^{-j-2}\varepsilon$ for $j\ge0$.
The sequence converges locally uniformly to an entire function $g$.
For each fixed strip norm the tail is Cauchy in that norm, so
$g\in\E$ and $\norm{g-f}_b<\varepsilon$.
\end{proof}

\section{The upper estimate for the widths}\label{upper}

We first record some consequences of \eqref{count}. The function
$N$ is strictly increasing and convex, with $N(0)=0$. Thus
\begin{equation}\label{conv}
 N(cs)\le cN(s)\quad(0<c\le1),\qquad
 N(cs)\ge cN(s)\quad(c\ge1).
\end{equation}
For $t>0$ put $M=\bw(t)$, so that $M\omega^{-1}(M)=t$.
We have $N(M)\le2t/\pi<t$. Integration over $[M,(1+\pi/2)M]$
gives $N((1+\pi/2)M)\ge t$. Consequently
\begin{equation}\label{scales}
 M\le N^{-1}(t)\le(1+\pi/2)M,\qquad
 \log t=o(M),\qquad M=o(t)\quad(t\to\infty).
\end{equation}
Indeed $\log t=\log M+\log\omega^{-1}(M)=o(M)$ and
$\omega^{-1}(M)\to\infty$.

For the proof of \eqref{asym} fix $0\le p<q$ and $0\le a<b$. Put
\[
 \tau=\frac{b-a}{q-p},\qquad s_n=N^{-1}(n/\tau).
\]
Thus $\tau N(s_n)=n$, $\log n=o(s_n)$ and $s_n=o(n)$.
We will prove that $-\log d_n(U_{q,b},U_{p,a})\sim(b-a)s_n$.

\begin{lemma}\label{grid}
Let $0\le p<q$ and $0<\eta<q-p$. There are $A>0$ and $h_0>0$
with the following property. Let $I$ be a bounded interval and
$f$ be holomorphic on $V_q$, with $|f(z)|\le1$ for $\Re z\in I$.
Suppose that $f$ vanishes at all points of $I^\circ\cap h\Z$, where
$0<h<h_0$. Then for $x\in I$ at distance at least $A$ from the
endpoints and $|y|\le p$,
\[
               |f(x+iy)|\le \exp\big(-\pi(q-p-\eta)/h\big).
\]
\end{lemma}

\begin{proof}
It suffices to consider $p>0$. For $p=0$, apply the case $p>0$
with $p'=\eta'=\eta/2$.
Write $\kappa=\pi/(4q)$, $\varphi(z)=\tanh(\kappa z)$ and
$t=\tan(\kappa p)$. The map $\varphi$ sends $V_q$ conformally onto
the unit disk. For $t<\rho<1$ put $A=\varphi^{-1}(\rho)>0$.
The inverse image of $|w|<\rho$ is contained in $|\Re z|<A$,
since $|\varphi(z)|\ge|\varphi(\Re z)|$. Hence
$w\mapsto f(x+\varphi^{-1}(w))$ is bounded by one on this disk.

For a real zero $u$ in the disk of radius $\rho$ the squared
modulus of the corresponding Blaschke factor at $iv$ is
\[
             \frac{\rho^2(v^2+u^2)}{\rho^4+u^2v^2}.
\]
It increases with $v^2$. Dividing out the factors corresponding
to all grid points with $|jh-x|<A$ and applying the maximum
principle gives
\[
 -\log|f(x+iy)|\ge\sum_{j\in\Z} K_\rho(jh-x),\qquad
 K_\rho(s)=
 \begin{cases}
 \displaystyle\log\left|
 \frac{\rho^2-it\varphi(s)}{\rho(it-\varphi(s))}\right|,& |s|<A,\\[4pt]
 0,& |s|\ge A .
 \end{cases}
\]
Indeed $\varphi(iy)=i\tan(\kappa y)$ and $|\tan(\kappa y)|\le t$.
The functions $K_\rho$ are nonnegative, continuous and compactly
supported. To check monotonicity, set $R=\rho^2$ and $u=\varphi(s)$.
For $|u|<\rho$ we have
\[
 \frac{\partial K_\rho(s)}{\partial R}
       =\frac{R^2-t^2u^2}{2R(R^2+t^2u^2)}>0,
\]
and $K_\rho$ vanishes at the ends of its support.
Thus $K_\rho(s)$ increases to $-\log|\tanh(\kappa(s+ip))|$
as $\rho\uparrow1$.

For $0<y\le q$ we have
\begin{equation}\label{integral}
 \int_\R-\log|\tanh(\kappa(s+iy))|\,ds=\pi(q-y).
\end{equation}
To see this, write the integrand as
\[
 \frac12\log\frac{\cosh(2\kappa s)+\cos(2\kappa y)}
                       {\cosh(2\kappa s)-\cos(2\kappa y)} .
\]
It is harmonic for $0<y<q$ and its derivatives up to order two
decay exponentially as $|s|\to\infty$, locally uniformly for
$0<y\le q$. The integral is therefore affine in $y$. Its value at
$q$ is zero and its left derivative there is
$-\int_\R 2\kappa\sech(2\kappa s)\,ds=-\pi$.

By monotone convergence we can choose $\rho$ so close to one that
$\int K_\rho>\pi(q-p-\eta/2)$. With $\rho$ now fixed, the sums
$h\sum_j K_\rho(jh-x)$ tend to this integral uniformly in $x$ by
uniform continuity and compact support. This proves the lemma.
\end{proof}

\subsection{Counting the zeros}\label{zeros}
For $s>0$ and an integer $J\ge2$ write $\delta=1/J$ and
\[
 x_j=\omega^{-1}(j\delta s),\qquad 0\le j\le J .
\]
Let $\mathcal I(s,J)$ consist of the intervals $[x_{j-1},x_j]$,
$1\le j\le J$, and their reflections about zero.
On either interval with index $j$ put
$v_I=(j-1)\delta s$ and $w_I=j\delta s$. Thus
$v_I\le W\le w_I$ on $I$, and
\begin{equation}\label{sums}
 N((1-\delta)s)\le
 \frac1\pi\sum_I |I|(s-w_I)\le N(s)\le
 \frac1\pi\sum_I |I|(s-v_I)\le N((1+\delta)s).
\end{equation}
The first and last inequalities follow by comparing the integrands
on each interval. For the first one the integrand vanishes outside
the union of the intervals.

Fix $0<\varepsilon<1$ and put $s=(1-\varepsilon)s_n$. Choose $J$
large and $0<\eta<q-p$ small enough that
$(1+\delta)(1-\varepsilon)<1$ and $a\delta+\tau\eta<b-a$.
Let $A$ be given by Lemma~\ref{grid}. We prescribe zeros at a set
$T$ of distinct real nodes as follows.

For each $I=[l,r]$ take the points of $(l+1,r-1)\cap h_I\Z$, where
\[
             h_I=\frac{\pi}{\tau(s-v_I)}\le \frac{\pi}{\tau\delta s}.
\]
This set is empty if $|I|\le2$. To treat the endpoints, put
\[
 M=\max_{|u|\le A+3/2,\ |y|\le p}
       |\tanh(\pi(u+iy)/(4q))|<1
\]
and choose $C>0$ with $M^C\le e^{-b}$. For every endpoint $x_0$
take all points of the common grid $h_*\Z$, $h_*=1/((C+1)s)$, in
$[x_0-1/2,x_0+1/2]$. Each such interval contains at least
$\lfloor(C+1)s\rfloor\ge Cs$ grid points for $s\ge1$. We take
$T$ to be the union of all these sets, counting each node only once.

The interior of each $I$ contributes at most $|I|/h_I+1$ nodes
from its own grid. The common grid contributes $O(s)$ nodes since
$J$ is fixed. By \eqref{sums} and \eqref{conv},
\[
 |T|\le \tau N((1+\delta)s)+O(s)
 \le (1+\delta)(1-\varepsilon)n+o(n)\le n
\]
for all large $n$. Interior nodes from different intervals are more
than two units apart, and every interior node is at distance at least
$1/2$ from the nodes selected near the endpoints. Since $s=o(n)$
and $J,\eta,A,C$ are fixed, the minimum spacing in $T$ is at least
\[
 \min\left\{\frac{\pi}{\tau s},\frac1{(C+1)s},\frac12\right\}
 \ge \frac1n\qquad\text{for all large }n.
\]

Let $L=\{f\in\E:f|_T=0\}$ and $f\in L\cap U_{q,b}$.
For $x\in I=[l,r]$ at distance at least $A+1$ from both endpoints
and $|y|\le p$, apply Lemma~\ref{grid} to $e^{bv_I}f$ on
$[l+1,r-1]$. This is valid for large $n$ since $h_I\le\pi/(\tau\delta s)$.
As
$\tau(q-p)=b-a$, we have
\begin{align*}
 \log |f(x+iy)|+aW(x)
 &\le -bv_I+aw_I-\tau(q-p-\eta)(s-v_I)\\
 &= -(b-a)s+a(w_I-v_I)+\tau\eta(s-v_I)\\
 &\le -(b-a-a\delta-\tau\eta)s .
\end{align*}
If $|x-x_0|\le A+1$ for an endpoint $x_0$, put
$T_0=h_*\Z\cap[x_0-1/2,x_0+1/2]$. Since $|f|\le1$ on $V_q$,
successive applications of the Schwarz lemma give, for $|y|\le p$,
\[
 |f(x+iy)|\le\prod_{t\in T_0}
 \left|\tanh\frac{\pi(x+iy-t)}{4q}\right|
 \le M^{|T_0|}\le e^{-bs}.
\]
Indeed, each factor maps $V_q$ conformally onto the unit disk, so
the quotient after each division remains bounded by one. Moreover,
$|x-t|\le A+3/2$ for $t\in T_0$. This also covers short intervals.
For $|x|\le x_J$ the weight contributes at most $e^{as}$.
For $|x|\ge x_J$ the weighted bound $e^{-(b-a)s}$ follows from
$\norm f_{q,b}\le1$ alone. Consequently
\begin{equation}\label{ker}
        \norm f_{p,a}\le e^{-(b-a-a\delta-\tau\eta)s}\norm f_{q,b}
                                          \qquad(f\in L).
\end{equation}

Point evaluations on $\R$ are continuous for $\norm{\cdot}_{q,b}$,
so $L$ is closed in this norm. Lift an Auerbach basis of $(\E,\norm{\cdot}_{q,b})/L$
to vectors of norm at most two. Since each coefficient functional
has norm one, the resulting linear section has norm at most $2n$.
Composing it with the quotient map gives a projection $Q$ with
kernel $L$, rank at most $n$ and norm at most $2n$ in
$\norm{\cdot}_{q,b}$. Its coefficient functionals are continuous on
$\E$, so $Q\colon\E\to\E$ is continuous. Applying \eqref{ker} to
$f-Qf$ yields
\[
 d_n(U_{q,b},U_{p,a})
 \le\sup_{f\in U_{q,b}}\norm{f-Qf}_{p,a}
 \le (1+2n)e^{-(b-a-a\delta-\tau\eta)s}.
\]
For fixed $\varepsilon$ let $\eta$ and $\delta$ decrease to zero
after passing to the limit inferior in $n$. Then let $\varepsilon$
decrease to zero. Since $\log n=o(s_n)$, we obtain
\begin{equation}\label{liminf}
 \liminf_{n\to\infty}\frac{-\log d_n(U_{q,b},U_{p,a})}{s_n}\ge b-a .
\end{equation}

\section{The lower estimate for the widths}\label{lower}

We retain the notation of Section~\ref{upper}. The next lemma uses
only \eqref{subexp} beyond the standing assumptions on the weight.

\begin{lemma}\label{local}
Fix $J\ge2$. There are constants $c_0,c_1>0$ and numbers
$d_j=d_j(s)>0$ with $d_j=o(x_j)$, $1\le j\le J$, such that the
following holds for all large $s$. For each $I\in\mathcal I(s,J)$
of index $j$ with $|I|>2d_j$, remove a length $d_j$ from each end to
obtain $I'$. Then there exists $H_I\in\E$ such that
\begin{align}
 |H_I(x+iy)|&\le2 &&(x\in\R,\ |y|\le q),\label{cap}\\
 |H_I(x+iy)|&\ge c_0 &&(x\in I',\ |y|\le p),\label{core}\\
 |H_I(x+iy)|e^{bW(x)}&\le e^{-c_1s^2}
                   &&(x\notin I,\ |y|\le q).\label{tail}
\end{align}
\end{lemma}

\begin{proof}
Put $R=\max(q,b)$, so that $\norm{\cdot}_{q,b}\le\norm{\cdot}_R$.
Choose $0<\sigma<\pi/(2(R+1))$ and set
\[
 \theta_j=\sup_{u\ge x_j}\frac{\log(1+\omega(u))}{u},\qquad
 d_j=\frac{\theta_j x_j+2\log(1+s)}{\sigma}\qquad(1\le j\le J).
\]
By \eqref{subexp}, $\theta_j\to0$, and $\log(1+s)=o(x_j)$ since
$\omega(x_j)=j s/J$. Hence $d_j=o(x_j)$ uniformly in $j$ for fixed $J$.
For $I=[l,r]$ as in the lemma let
\[
 g_I(z)=\exp\!\left(-e^{\sigma(z-r+d_j)}-e^{\sigma(l+d_j-z)}\right).
\]
Its modulus is at most one on $V_{R+1}$ and at least $e^{-2}$
when $\Re z\in I'$ and $|\Im z|\le p$.
For $x\notin I$ put $t=\dist(x,I)$. For $|y|\le R+1$ we have
\[
 -\log |g_I(x+iy)|\ge c\, e^{\sigma(d_j+t)}
        =c(1+s)^2 e^{\theta_j x_j+\sigma t},\qquad
                c=\cos(\sigma(R+1))>0.
\]
On either half-axis $|x|\le x_j+t$, so
$W(x)\le\omega(x_j+t)\le e^{\theta_j(x_j+t)}$.
For large $s$ we have $\theta_j<\sigma/2$ for all $j$.
Thus $g_I\in\mathcal U_\omega(V_{R+1})$, since the last bound on
$W(x)$ grows more slowly in $t$ than $e^{\sigma t}$.
Moreover, for $x\notin I$ and $|y|\le q$,
\[
 \log |g_I(x+iy)|+bW(x)
 \le -\big(c(1+s)^2-b\big)e^{\theta_j x_j+\sigma t}
 \le -cs^2/2 .
\]
By Lemma~\ref{density} choose $H_I\in\E$ with
$\norm{H_I-g_I}_R<e^{-s^2}$. The three estimates follow for all
large $s$ with $c_0=e^{-2}/2$ and $c_1=c/4$, including the boundary
lines by continuity.
\end{proof}

\subsection{Counting the exponentials}
Take $s=(1+\varepsilon)s_n$ for $\varepsilon>0$ and choose $J$ so
that $(1-\delta)(1+\varepsilon)>1$. Discard the intervals with
$|I|\le2d_j$. On each remaining interval put $\ell_I=|I'|$ and consider
\begin{equation}\label{modes}
 H_I(z)e^{i\xi z},\qquad
         \xi=2\pi k/\ell_I,\quad k\in\Z,\quad |\xi|\le \tau(s-w_I).
\end{equation}
All these functions belong to $\E$, since each exponential is
bounded on every fixed strip. We show that at least $n+1$ pairs
$(I,\xi)$ are available. Put $D_s=\sum_I|I|(s-w_I)$ before discarding
intervals. On the positive half-axis,
\[
 x_j(s-j\delta s)
 \le \sum_{i=1}^j(x_i-x_{i-1})(s-i\delta s)\le D_s/2 .
\]
Thus the total loss from trimming and discarding on both half-axes
is bounded by
\[
 4\sum_{j=1}^J d_j(s-j\delta s)
 \le 2J D_s\max_{1\le j\le J}\frac{d_j}{x_j}=o(D_s).
\]
In particular, we need no control of $d_j/(x_j-x_{j-1})$.
Each retained interval contributes
$2\lfloor\tau\ell_I(s-w_I)/(2\pi)\rfloor+1$ frequencies.
By \eqref{sums}, \eqref{conv} and $\tau N(s_n)=n$, the total is at least
\[
 (1-o(1))\tau D_s/\pi-2J
 \ \ge\ (1-o(1))(1-\delta)(1+\varepsilon)n-2J> n
\]
for all large $n$.

\subsection{A uniform lower bound on the span}\label{span}
Select any $n+1$ of the pairs in \eqref{modes} and form a combination
\[
 f(z)=\sum_{I,\xi} c_{I,\xi} H_I(z)e^{i\xi z},\qquad
 \max_{I,\xi}|c_{I,\xi}|e^{bw_I+q|\xi|}=1 .
\]
Each summand has norm at most two in $\norm{\cdot}_{q,b}$ by
\eqref{cap} and \eqref{tail}. Thus $\norm f_{q,b}\le2(n+1)$.
Choose $(I,\xi)$ attaining the maximum and let
$y=-p\,\operatorname{sgn}\xi$, with $y=0$ when $\xi=0$.

On $I'+iy$ use the normalized $L^2$-norm with measure $dx/\ell_I$.
By \eqref{core} and orthogonality of the exponentials before
multiplication by $H_I$,
\[
 \left(\frac1{\ell_I}\int_{I'}\left|H_I(x+iy)
            \sum_\zeta c_{I,\zeta}e^{i\zeta(x+iy)}\right|^2 dx\right)^{1/2}
 \ge c_0\left(\sum_\zeta |c_{I,\zeta}|^2 e^{-2\zeta y}\right)^{1/2}.
\]
For $x\in I'$ and a different interval $K$ we have $x\notin K$ and
$av_I\le bW(x)$. By \eqref{tail},
\[
 e^{av_I}|c_{K,\zeta}H_K(x+iy)e^{i\zeta(x+iy)}|
 \le e^{-c_1s^2}\exp\big(av_I-bW(x)-bw_K-(q-p)|\zeta|\big)
 \le e^{-c_1s^2}.
\]
Since $\norm f_{p,a}$ is at least $e^{av_I}$ times the normalized
$L^2$-norm of $f$ on $I'+iy$, we obtain
\begin{align*}
 \norm f_{p,a}
 &\ge c_0 e^{av_I}|c_{I,\xi}|e^{p|\xi|}-(n+1)e^{-c_1s^2}\\
 &=c_0 e^{-(b-a)w_I-(q-p)|\xi|-a(w_I-v_I)}
                            -(n+1)e^{-c_1s^2}\\
 &\ge \tfrac12 c_0 e^{-(b-a+a\delta)s}
\end{align*}
for all large $n$. Here $(q-p)|\xi|\le(b-a)(s-w_I)$,
$w_I-v_I=\delta s$ and $\log n=o(s)$. In particular the selected
functions are linearly independent.

For any linear subspace $F\subset\E$ of dimension at most $n$,
an Auerbach basis
of $(F,\norm{\cdot}_{p,a})$ and the Hahn--Banach theorem give a
projection $P$ onto $F$ of norm at most $n$ in $\norm{\cdot}_{p,a}$.
Choose a nonzero combination in $\ker P$ and normalize its coefficients
as above. For $g\in F$ we have $(1-P)(f-g)=f$, hence
$\norm{f-g}_{p,a}\ge\norm f_{p,a}/(1+n)$. Dividing $f$ by $2(n+1)$
therefore gives
\[
 d_n(U_{q,b},U_{p,a})\ge \frac{c_0}{4(n+1)^2}
                         e^{-(b-a+a\delta)(1+\varepsilon)s_n}.
\]
Letting $n\to\infty$, then $\delta\downarrow0$ and finally
$\varepsilon\downarrow0$ proves \eqref{asym} in view of \eqref{liminf}.

\subsection{Linear approximation, Gelfand widths and sampling}\label{gelfand}
For these balls put
\[
 a_n=\inf_{\operatorname{rank}T\le n}\sup_{f\in U_{q,b}}\norm{f-Tf}_{p,a},
 \qquad
 c_n=\inf_{\operatorname{codim}L\le n}
              \sup_{f\in U_{q,b}\cap L}\norm f_{p,a} ,
\]
where $T\colon\E\to\E$ is continuous and linear and $L$ is a closed
subspace of $\E$. The projection $Q$ and its kernel in
Section~\ref{zeros} give the respective upper bounds. For the lower
bounds, $a_n\ge d_n(U_{q,b},U_{p,a})$ and each such $L$ meets the
span in Section~\ref{span} nontrivially. Hence
$-\log a_n\sim-\log c_n\sim(b-a)s_n$.

For an algorithm $A\colon\E\to\E$ write
\[
 e(A)=\sup_{f\in U_{q,b}}\norm{f-A(f)}_{p,a}.
\]
Let $g_n^{\mathrm{lin}}$ be the infimum of $e(A)$ over all formulas
\[
 A(f)=\sum_{j=1}^m f(t_j)u_j,\qquad
 m\le n,\quad t_1,\ldots,t_m\in\R\ \text{distinct},\quad u_j\in\E .
\]
Let $g_n^{\mathrm{ad}}$ be the infimum of $e(A)$ over all deterministic
algorithms using at most $n$ exact function values on $\R$.
Each choice of a node, the decision to stop and the output depend
only on the data already collected. The reconstruction may be nonlinear.

\begin{corollary}[Sampling on the real axis]\label{sampling}
Under the assumptions of Theorem~\ref{width},
\[
 -\log g_n^{\mathrm{ad}}\sim -\log g_n^{\mathrm{lin}}
 \sim (b-a)N^{-1}\!\left(\frac{q-p}{b-a}\,n\right).
\]
The asymptotic for $g_n^{\mathrm{lin}}$ remains valid if we require
$|t_i-t_j|\ge 1/n$ for $i\ne j$.
\end{corollary}

\begin{proof}
For the lower bound we use the standard argument with indistinguishable
inputs (compare \cite[proof of Propositions~4.1 and~4.2]{KNU}).
Apply an adaptive algorithm to the zero function and let $L$ be the
common kernel of the evaluations it makes. Then $L$ is closed and
has codimension at most $n$. For $f\in U_{q,b}\cap L$ the inputs $f$
and $-f$ yield the same successive values as the zero function.
The algorithm therefore stops at the same step and returns the
same $v\in\E$ for both inputs. Since
\[
 \max\{\norm{f-v}_{p,a},\norm{-f-v}_{p,a}\}\ge\norm f_{p,a},
\]
we have $c_n\le g_n^{\mathrm{ad}}\le g_n^{\mathrm{lin}}$.

For the upper bound fix $\varepsilon,J,\eta$ as in
Section~\ref{zeros}. For all sufficiently large $n$ the set
$T=\{t_1,\ldots,t_m\}$ constructed there has $m\le n$ and minimum
spacing at least $1/n$. Define $Df=(f(t_j))_{j=1}^m$. Since
$\ker Q=\ker D$, the map $Df\mapsto Qf$ is well defined and
extends linearly to a map $R\colon\C^m\to\E$. Thus, writing $e_j$
for the standard unit vectors of $\C^m$, we have
\[
 Qf=\sum_{j=1}^m f(t_j)Re_j,\qquad
 e(Q)\le (1+2n)e^{-(b-a-a\delta-\tau\eta)s}.
\]
Taking limits as in \eqref{liminf} and using the asymptotic
formula for $c_n$ proves both assertions.
\end{proof}

The proof gives no bound on the amplification of errors in the
sampled values.

\subsection{Diametral dimension}
For a Fr\'echet space $X$ with a decreasing fundamental sequence
$(B_j)$ of zero neighbourhoods, recall that
\[
 \Delta(X)=\{c\in\C^\N:\forall j\ \exists k>j\quad
                    |c_n|d_n(B_k,B_j)\to0\}.
\]
It is independent of the chosen sequence and invariant under
isomorphisms, by the monotonicity and homogeneity of the widths.
If the $B_j$ are the unit balls of an increasing sequence of
defining norms, we may use them directly. Indeed, the balls
$2^{-j}B_j$ form a neighbourhood base and
$d_n(2^{-k}B_k,2^{-j}B_j)=2^{j-k}d_n(B_k,B_j)$.

For $\E$ we use the diagonal balls $U_p=U_{p,p}$, $p\in\N$.
Taking $p=1$ and using \eqref{asym} with $a=p$, $b=q$ shows that each
$c\in\Delta(\E)$ satisfies $|c_n|\le C e^{H\lambda_n}$ for some
$C,H>0$. Conversely, for a sequence with this bound choose $q>p+H$
for each $p$. Then $|c_n|d_n(U_q,U_p)\to0$. By \eqref{scales}
this proves \eqref{delta} and completes the proof of
Theorem~\ref{width}.

\section{A characterization of property \texorpdfstring{$\Om$}{(Omega)}}\label{omega}

In terms of the diagonal balls, property $\Om$ means that for every
$p\in\N$ there exists $m\ge p$ such that for each integer $k\ge m$
there are $C,L>0$ with
\begin{equation}\label{omega-def}
             U_m\subset e^{-r}U_p+Ce^{Lr}U_k\qquad(r>0).
\end{equation}
With $t=e^r$, this is the usual formulation with coefficients
$t^{-1}$ and $Ct^L$, since $U_m\subset t^{-1}U_p$ for $0<t\le1$.
We prove the necessity of $\Ainfty$ by estimating point evaluations.

\subsection{Point evaluations}
For $x\ge0$, $b>0$ and $k\in\N$, set
\[
 B_b(x)=\int_0^\infty(1+\omega(x+t))e^{-bt}\,dt,\qquad
 M_k(x)=\sup_{f\in U_k}|f(x)|.
\]
The integrals are finite by \eqref{subexp}.

\begin{lemma}\label{eval}
For every $m\in\N$ there are $a,C>0$ such that
$M_m(x)\ge e^{-CB_a(x)}$ for all $x\ge0$. For the upper bound,
if $b>0$ and $k\in\N$ satisfy $k>\pi/(2b)$, then
\begin{equation}\label{evalupper}
 M_k(x)\le\exp\!\left(-\frac{kb}{\pi}\left(B_b(x)-\frac1b\right)\right)
                     \qquad(x\ge0).
\end{equation}
\end{lemma}

\begin{proof}
Fix $0<a<\pi/(2(m+1))$. The integral
\[
       K(z)=\int_{\R}\frac{1+W(t)}{\cosh(a(z-t))}\,dt
\]
defines a holomorphic function on $V_{m+1}$, by \eqref{subexp}.
For $|v|<\pi/2$,
\[
 \Re\sech(u+iv)=\frac{\cosh u\cos v}{\sinh^2u+\cos^2v}
                          \ge \frac{\cos v}{\cosh u}.
\]
For $\Re z\ge0$ integrate over $[\Re z,\Re z+1]$ and for $\Re z<0$
over $[\Re z-1,\Re z]$. The real part of the integrand is positive
everywhere, so $\Re K(z)\ge c(1+W(\Re z))$ on $V_{m+1}$ for
some $c>0$. On the real axis,
$K(x)\le4B_a(x)$ for $x\ge0$, since $W(x\pm t)\le\omega(x+t)$
for $t\ge0$.

Choose $D>0$ with $Dc\ge m$. The function
$g_\delta(z)=\exp(-DK(z)-\delta\cosh(az))$ belongs to
$\mathcal U_\omega(V_{m+1})$ for each $\delta>0$ and
$\norm{g_\delta}_m\le1$. By Lemma~\ref{density} we may approximate it
in $\norm{\cdot}_m$ by functions of $\E$. Dividing the approximants
by one plus the error and passing to the limit gives
$M_m(x)\ge |g_\delta(x)|$. Now let $\delta\downarrow0$.

For the upper estimate we map the unit disk conformally onto
$V_{\pi/(2b)}$ by
\[
 \psi(\zeta)=x+b^{-1}\log\frac{1+\zeta}{1-\zeta},\qquad \psi(0)=x .
\]
Here we use the branch of the logarithm with $\log 1=0$.
For $f\in U_k$, the function $-\log|f\circ\psi|$ is nonnegative,
with $-\log 0=+\infty$.

The submean inequality for $\log|f\circ\psi|$ on circles of
radius tending to one and Fatou's lemma yield
\[
 -\log |f(x)|\ge\frac{kb}{\pi}
                       \int_\R\frac{W(x+t)}{\cosh(bt)}\,dt.
\]
Indeed on each boundary semicircle
$t=b^{-1}\log|\cot(\theta/2)|$ and
$|d\theta/dt|=b/\cosh(bt)$. The two boundary lines lie inside $V_k$.
Restrict to $t\ge0$ and use $\sech(bt)\ge e^{-bt}$ to obtain \eqref{evalupper}.
\end{proof}

\begin{proposition}\label{necessary}
If $\E\ne\{0\}$ has property $\Om$, then $\omega$ satisfies $\Ainfty$.
\end{proposition}

\begin{proof}
Choose $m$ in \eqref{omega-def} for $p=1$ and let $a,C_0$ be
the constants in the lower estimate of Lemma~\ref{eval} for this
$m$. Given $b>0$, choose $k\ge m$ with $k>\pi/(2b)$. Then
\[
 e^{-C_0 B_a(x)}\le M_m(x)
          \le e^{-r}+Ce^{Lr} M_k(x).
\]
Set $r=C_0 B_a(x)+\log 2$. By \eqref{evalupper}, taking logarithms
and using $B_a(x)\ge1/a$ gives
\begin{equation}\label{compare}
             B_b(x)\le C_b B_a(x)\qquad(x\ge0).
\end{equation}
Indeed the substitution gives
$\frac12 e^{-C_0 B_a(x)}\le C 2^L e^{LC_0 B_a(x)}M_k(x)$,
and the number $a$ is independent of $b$.

Fix $0<b<a$ and take $T>0$ so large that
$C_b e^{-(a-b)T}\le1/2$. The part of $B_a(x)$ over $[T,\infty)$
is at most $e^{-(a-b)T}B_b(x)\le B_a(x)/2$. Thus
\[
       B_b(x)\le (2C_b/a)(1+\omega(x+T)).
\]
For $t\ge T$ and $u\ge0$, the integral defining $B_b(t-T)$ over
$[T+u,\infty)$ is at least
$b^{-1}e^{-b(T+u)}(1+\omega(t+u))$.
Combining these inequalities gives \eqref{A} with $\mu=b$ for $t\ge T$.
For $0\le t<T$ the same conclusion follows from \eqref{subexp}.
Since $b$ can be arbitrarily small, this proves $\Ainfty$.
\end{proof}

\subsection{Sufficiency}
For completeness we give a short proof of
\cite[Proposition~3.1]{D} in the entire case. It uses the same
approximation on strips as the lower estimate for the widths.

\begin{proposition}\label{suff}
If $\omega$ satisfies $\Ainfty$, then $\E$ has property $\Om$.
\end{proposition}

\begin{proof}
Fix $p\in\N$, put $m=p+1$, and take $k\ge m$ and $f\in U_m$.
We construct a holomorphic cutoff. Choose $0<a<\pi/(2(k+1))$,
then $B>0$ with $18e^{-aB}\le e^{-1}$. For an integer $r\ge1$
let $A=\omega^{-1}(5r)+B$ and put
\[
 t(z)=\exp\!\big(-e^{-aA}(e^{az}+e^{-az})\big),\qquad
 \chi(z)=\sum_{j=r}^{2r-1}\binom{2r-1}{j}
                          t(z)^j(1-t(z))^{2r-1-j}.
\]
On $V_{k+1}$ we have $|t|\le1$ and $|1-t|\le2$. In the binomial
expansion of $(t+(1-t))^{2r-1}$, the terms defining $\chi$ contain
$t^r$ and the remaining terms contain $(1-t)^r$. After factoring
out these powers, each sum is bounded in modulus by $3^{2r-1}$.
Thus $|\chi|\le9^r|t|^r$ and $|1-\chi|\le9^r|1-t|^r$.
If $|\Re z|\le A-B$, then $|1-t(z)|\le 2e^{-aB}$, by
$|1-e^{-w}|\le|w|$ for $\Re w\ge0$. Elsewhere $W(\Re z)\ge5r$.
Hence
\[
          \norm{(1-\chi)f}_p\le e^{-r}+(1+9^r)e^{-5r}\le3e^{-r}.
\]
Applying \eqref{A} with $\mu=a/2$ first to the shift $B$ and
then to $u\ge0$ gives $\omega(A)\le Cr$ and
$\omega(A+u)\le C'r e^{au/2}$. For $z\in V_{k+1}$ with
$|\Re z|=A+u$ and for $h>0$ we obtain
\[
 |\chi(z)|e^{hW(\Re z)}
 \le9^r\exp\!\left(r[C_h e^{au/2}-\cos(a(k+1))e^{au}]\right).
\]
For $|\Re z|\le A$ use $9^r e^{h\omega(A)}$. It follows that
$\chi\in\mathcal U_\omega(V_{k+1})$ and $\norm\chi_k\le Ce^{C'r}$.

Take $F_T$ as in \eqref{Fourier} with $b=p$. Choosing $T=Dr$
with $D\ge1$ and $\pi D>C'+1$, we get
$\norm{\chi(F_T-f)}_p\le Ce^{-r}$ and
$\norm{\chi F_T}_k\le Ce^{Lr}$, uniformly in $f$ and $r$.
Since $\chi F_T\in\mathcal U_\omega(V_{k+1})$, Lemma~\ref{density}
gives $g\in\E$ with $\norm{g-\chi F_T}_k\le e^{-r}$.
Consequently $\norm{f-g}_p\le Ce^{-r}$ and $\norm g_k\le Ce^{Lr}$
for some $C\ge1$ and $L>0$. For any real $u>0$ take
$r=\lceil u+\log C\rceil$ to obtain \eqref{omega-def} with
parameter $u$, after increasing the constant there.
\end{proof}

\section{Power series representations}\label{representation}

The next lemma supplies the remaining hypotheses for the
representation theorem and an embedding used in Section~\ref{examples}.
For $\omega(t+1)=O(\omega(t))$, Debrouwere proved $\DN$ in
\cite[Proposition~3.8]{D}. Taking Taylor coefficients of the
translates $f(\,\cdot+j)$ in the proof of \cite[Proposition~4.6]{D}
gives the map used below. A submean estimate removes the growth
assumption on $\omega(t+1)$. Recall that $\DN$ for a Fr\'echet space
with an increasing fundamental sequence of norms $(p_j)$ means
\[
       \exists j\ \forall m\ge j\ \exists k\ge m,\ C>0
                    \qquad p_m^2\le C p_j p_k .
\]

\begin{lemma}\label{jets}
The space $\E$ embeds topologically into $\La((\bw(n))_{n\ge1})$.
It is nuclear and satisfies $\DN$.
\end{lemma}

\begin{proof}
For $j\in\Z$, $\ell=0,1,\ldots$, set
\[
 (Jf)_{j,\ell}=f^{(\ell)}(j)/\ell!,\qquad
 P_h(c)=\sup_{j,\ell}|c_{j,\ell}|\exp(h(W(j)+\ell))\quad(h\in\N).
\]
Fix $h$, set $\rho=e^{h+1}$ and take $q>3\max(\rho,h)$.
If $|z-j|\le\rho$, at least one third of the circle with centre
$z$ and radius $2\rho$ lies in $|\Re w|\ge|j|$. For $j\ge0$ use
the arc with $\Re(w-z)\ge\rho$, and for $j<0$ the opposite arc.
The whole circle lies in $V_q$. The submean inequality for
$\log|f|$ gives
\[
              |f(z)|\le\norm f_q e^{-q W(j)/3}.
\]
Cauchy's estimates now give $P_h(Jf)\le\norm f_q$.

Conversely, for $z=x+iy\in V_p$ choose an integer $j$ on the same
side of zero as $x$ with $|j|=\lceil|x|\rceil$. Then $W(x)\le W(j)$
and $|z-j|\le p+1$. The Taylor expansion at $j$ gives
$\norm f_p\le2P_h(Jf)$ whenever $h\ge p$ and $e^h\ge2(p+1)$.
Thus $J$ is a topological embedding into the sequence space defined
by the $P_h$.

To identify this sequence space, arrange the numbers $W(j)+\ell$ in
nondecreasing order, with multiplicities, as $(\eta_n)_{n\ge1}$.
Let $H(s)$ count those not exceeding $s$ and put $g=\omega^{-1}$.
Counting pairs $(j,\ell)$ gives
\[
 (2\lfloor g(s/2)\rfloor+1)(\lfloor s/2\rfloor+1)
 \le H(s)\le (2g(s)+1)(s+1).
\]
Indeed, for the lower bound we take $W(j),\ell\le s/2$.
For $M=\bw(n)$ we have $Mg(M)=n$, so for large $n$
\[
 H(M/8)\le 6(M/8)g(M)<n,\qquad H(2M)\ge Mg(M)=n .
\]
Thus $\eta_n\asymp\bw(n)$, where $\asymp$ denotes two-sided bounds
by positive constant multiples for all sufficiently large $n$.
After rearrangement the sequence space is therefore
$\La((\bw(n))_{n\ge1})$ with an equivalent system of norms.

The completion in the original norm $P_h$ is the weighted $c_0$-space
with weights
$e^{h(W(j)+\ell)}$. Indeed, $P_{h+1}<\infty$ implies decay after
multiplication by these weights, and all finitely supported sequences
belong to the space. The canonical map between the completions at
levels $h+1$ and $h$ is the sum of the rank-one coordinate maps
of norms $e^{-W(j)-\ell}$. These norms are summable, so the sequence space
is nuclear. Nuclearity passes to subspaces, and $P_h^2\le P_1P_{2h-1}$
gives $\DN$ on the image.
\end{proof}

\begin{proof}[Proof of Theorem~\ref{structure}]
The equivalence of (i) and (ii) follows from
Propositions~\ref{necessary} and \ref{suff}. Assume (ii).
We will use the theorem of Aytuna, Krone and Terzio\u{g}lu
\cite[Theorem~2.2]{AKT} that an infinite-dimensional nuclear
Fr\'echet space $X$ with $\DN$ and $\Om$ is isomorphic to a power
series space of infinite type if $\Delta(X\times X)=\Delta(X)$.
The space $\E$ is infinite-dimensional, since for any nonzero
$H\in\E$ the functions $H(z)e^{ijz}$, $j\ge1$, are linearly
independent elements of $\E$.

In our case $\bw(2t)\le2\bw(t)$, by the monotonicity of
$\omega^{-1}$ in \eqref{beta}. If $c\in\Delta(\E)$, it follows
from \eqref{delta} that
$(\max(|c_{2j}|,|c_{2j+1}|))_{j\ge1}\in\Delta(\E)$, since
$\bw(2j+1)\le4\bw(j)$. Approximation in the two factors gives
\[
 d_{2j+i}(U_q\times U_q,U_p\times U_p)
          \le d_j(U_q,U_p)\qquad(i=0,1).
\]
Hence $\Delta(\E)\subseteq\Delta(\E\times\E)$. Projection onto
the first factor gives the reverse inclusion. By Lemma~\ref{jets}
and the cited theorem, $\E$ is isomorphic to a power series space
$X_\gamma$ of infinite type for some nondecreasing sequence of
exponents $\gamma$.

To cover the usual norm conventions, write $B_h^\gamma$ for the
unit ball of $\norm{(c_j e^{h\gamma_j})_j}_{\ell^r}$ in $X_\gamma$,
with $r$ fixed in $\{1,2,\infty\}$ according to the convention used.
In each case
\begin{equation}\label{exact}
             d_n(B_q^\gamma,B_p^\gamma)=e^{-(q-p)\gamma_{n+1}}
                                  \qquad(q>p>0).
\end{equation}
Truncation gives the upper bound. For the lower bound project
onto the first $n+1$ coordinates. There the projected $q$-ball
contains $e^{-(q-p)\gamma_{n+1}}$ times the projected $p$-ball.
A functional of norm one for the $p$-norm annihilating the
projected approximating subspace gives the result.
Thus $\Delta(X_\gamma)$ consists of the sequences bounded in
modulus by $Ce^{H\gamma_{n+1}}$ for some $C,H>0$.
Testing the equality $\Delta(X_\gamma)=\Delta(\E)$ on
$(e^{\gamma_{n+1}})_n$ and $(e^{\bw(n)})_n$ gives
$\gamma_{n+1}\asymp\bw(n)$ by \eqref{delta}.
Since $\bw(n+1)\le2\bw(n)$, also $\gamma_n\asymp\bw(n)$.
By \eqref{scales}, $\sum_j e^{-\gamma_j}<\infty$, so
\[
 \sum_j |c_j|e^{h\gamma_j}\le
 \Big(\sum_j e^{-\gamma_j}\Big)\sup_j |c_j|e^{(h+1)\gamma_j}.
\]
All three conventions therefore give the same topology, and
$X_\gamma\simeq\La((\bw(n))_{n\ge1})$. This proves (iii).

Clearly (iii) implies (iv). Finally $\La(\gamma)$ satisfies
$\Om$ for every $\gamma$. Using the supremum norms, take $m=p+1$
in \eqref{omega-def} and split a sequence in $B_m^\gamma$ at $\gamma_j=r$.
The part with $\gamma_j>r$ has $p$-norm at most $e^{-r}$ and
the remaining part has $k$-norm at most $e^{(k-m)r}$. Thus one
may take $L=\max(1,k-m)$ and $C=1$.
This proves (iv)$\Rightarrow$(ii).
\end{proof}

\section{Embeddings, quotients and examples}\label{examples}

For two weights write $\nu\preceq\omega$ if there exists $C\ge1$
such that
\begin{equation}\label{order}
             \nu(t)\le C\omega(Ct)\qquad\text{for all sufficiently large }t .
\end{equation}
The dilation inside the argument is relevant when the weights do
not satisfy the doubling condition. For related isomorphism criteria
for Beurling--Bj\"orck spaces under doubling and Gabor accessibility
assumptions see Debrouwere and Neyt \cite[Theorem~6.1 and
Corollary~6.4]{DN}.

\begin{lemma}\label{translate}
For any two weights, $\nu\preceq\omega$ if and only if
$\beta_\nu(n)=O(\bw(n))$.
\end{lemma}
\begin{proof}
By monotonicity and $\bw(2s)\le2\bw(s)$, the estimate on integers
is equivalent to $\beta_\nu(s)=O(\bw(s))$ as the real variable
$s$ tends to infinity.
Put $s=t\nu(t)$, $y=\bw(s)$. Then
$\beta_\nu(s)=\nu(t)$ and $y=\omega(t\nu(t)/y)$.
If $\nu(t)\le Cy$, then $y\le\omega(Ct)$, which gives \eqref{order}.
Conversely, if \eqref{order} holds and $\nu(t)>Cy$ for some large
$t$, then $y>\omega(Ct)\ge\nu(t)/C$, a contradiction.
\end{proof}

\begin{theorem}\label{emb}
Suppose that $\E$ and $E_\nu$ are nonzero. If $\E$ is isomorphic to a
subspace or a quotient of $E_\nu$, then $\nu\preceq\omega$.

Suppose now that $\nu$ satisfies $\Ainfty$. Then the following
statements hold.
\begin{enumerate}
\item[\rm (i)] $\E$ embeds topologically into $E_\nu$ if and only if
$\nu\preceq\omega$.
\item[\rm (ii)] $\E$ is isomorphic to a quotient of $E_\nu$ if and
only if it is isomorphic to a complemented subspace of $E_\nu$.
These conditions hold precisely when $\nu\preceq\omega$ and
$\omega$ satisfies $\Ainfty$.
\item[\rm (iii)] $\E\simeq E_\nu$ if and only if $\omega$ satisfies
$\Ainfty$ and both $\nu\preceq\omega$ and $\omega\preceq\nu$.
\end{enumerate}
\end{theorem}

\begin{proof}
For a weight $\sigma$ use superscripts $\sigma$ to distinguish the
diagonal norms, their unit balls and the numbers $\lambda_n$ in
\eqref{count}. Write $d_n^\sigma(q,p)$ and $c_n^\sigma(q,p)$ for
the Kolmogorov and Gelfand widths of $U_q^\sigma$ relative to
$U_p^\sigma$.

First let $T\colon\E\to E_\nu$ be a topological embedding.
There are $p,q\in\N$, $q>1$, and $C,D>0$ such that
\[
 \norm x_1^\omega\le C\norm{Tx}_p^\nu,\qquad
 \norm{Tx}_{p+1}^\nu\le D\norm x_q^\omega .
\]
For every closed subspace $L$ of $E_\nu$ of codimension at most $n$,
$T^{-1}(L)$ is closed and has codimension at most $n$ in $\E$.
Since $T(U_q^\omega\cap T^{-1}(L))\subset D(U_{p+1}^\nu\cap L)$,
taking the infimum over $L$ gives
\[
                  c_n^\omega(q,1)\le CD\,c_n^\nu(p+1,p).
\]

Next let $S\colon E_\nu\to\E$ be a continuous linear surjection.
By continuity and the open mapping theorem there are $p,q\in\N$,
$q>1$, and $C,D>0$ with
\[
 S(U_p^\nu)\subset C U_1^\omega,\qquad
 U_q^\omega\subset D S(U_{p+1}^\nu).
\]
Mapping an approximating subspace by $S$ gives
\[
                  d_n^\omega(q,1)\le CD\,d_n^\nu(p+1,p).
\]
Taking negative logarithms and using Section~\ref{gelfand} for
$c_n$ and \eqref{asym} for $d_n$, we obtain in either case
\[
 (1+o(1))\lambda_n^\nu
 \le (q-1+o(1))\lambda_n^\omega+\log(CD).
\]
Thus $\lambda_n^\nu=O(\lambda_n^\omega)$. By \eqref{scales} and
Lemma~\ref{translate} this implies $\nu\preceq\omega$.

Now suppose that $\nu$ satisfies $\Ainfty$ and $\nu\preceq\omega$.
Put $\alpha_n=\bw(n)$ and $\gamma_n=\beta_\nu(n)$.
By Lemma~\ref{translate}, $\gamma_n=O(\alpha_n)$. Let
\[
 k_n=\min\{j\ge1:\gamma_j\ge\alpha_n\},\qquad j_n=n+k_n .
\]
For this choice of coordinates compare \cite[Lemma~15 and the proof
of Lemma~16]{V} and, for an earlier special case, \cite[proof of
Corollary~3.3]{B}.
Since $(k_n)$ is nondecreasing, $(j_n)$ is strictly increasing.
For large $n$ we have $k_n\ge2$ and
$\gamma_{k_n}\le2\gamma_{k_n-1}<2\alpha_n$. Hence
\[
 \alpha_n\le\gamma_{j_n}\le2\max(\gamma_n,\gamma_{k_n})
                                      =O(\alpha_n).
\]
Thus $\La(\alpha)$ is isomorphic to the coordinate subspace of
$\La(\gamma)$ with indices $(j_n)$. The coordinate projection is
continuous, so this subspace is complemented. Lemma~\ref{jets} and
Theorem~\ref{structure} now give the embeddings required for (i),
\[
 \E\hookrightarrow\La(\alpha)\hookrightarrow\La(\gamma)\simeq E_\nu .
\]

If $\omega$ also satisfies $\Ainfty$, Theorem~\ref{structure} gives
$\E\simeq\La(\alpha)$, so the coordinate subspace just constructed
gives a complemented embedding. Every complemented subspace is
isomorphic to a quotient.

Conversely, let $S\colon E_\nu\to\E$ be a continuous linear
surjection. We show that $\Om$ passes to $\E$. Fix $p$ and
take $i$ with $S(U_i^\nu)\subset C U_p^\omega$. Since $E_\nu$ has
$\Om$ by Theorem~\ref{structure}, choose $j\ge i$ as in
\eqref{omega-def} for $i$. By openness take $m\ge p$ with
$U_m^\omega\subset D S(U_j^\nu)$, where we may assume $C,D\ge1$.
For any $k\ge m$ choose $l\ge j$ with
$S(U_l^\nu)\subset F U_k^\omega$ for some $F>0$. Applying $DS$ to
\eqref{omega-def} at the levels $i,j,l$ gives constants $C',L>0$
such that
\[
 U_m^\omega\subset CD e^{-r}U_p^\omega+C'e^{Lr}U_k^\omega
                                          \qquad(r>0).
\]
Replacing $r$ by $r+\log(CD)$ gives $\Om$ for $\E$. Hence $\omega$
satisfies $\Ainfty$ by Proposition~\ref{necessary}. This proves (ii).

Finally, an isomorphism gives both orders by the first assertion
and implies $\Ainfty$ for $\omega$ by (ii). Conversely, the two
orders give $\alpha_n\asymp\gamma_n$, so (iii) follows from
Theorem~\ref{structure}.
\end{proof}

The criteria in Theorem~\ref{emb} also follow from the structure
theory of Vogt and Wagner \cite{VW} and Vogt \cite{V}. Indeed,
$\gamma_n=\beta_\nu(n)$ satisfies $\gamma_{2n}\le2\gamma_n$, and
$\E$ is Hilbertizable by Lemma~\ref{jets} and \eqref{scales}.
By \cite[Definition~1]{V}, \eqref{delta} and Lemma~\ref{translate},
\[
 \E\text{ is }\gamma\text{-nuclear}
 \iff (e^{r\gamma_n})_n\in\Delta(\E)\ \text{for every }r>0
 \iff \nu\preceq\omega .
\]
By \eqref{delta}, $E_\nu$ itself is $\gamma$-nuclear. This property
passes to subspaces and quotients \cite[Proposition~2]{V}, giving
the necessary comparison of the weights without assuming $\Ainfty$.
When $\nu$ satisfies $\Ainfty$,
Theorem~\ref{structure} identifies $E_\nu$ with $\La(\gamma)$.
Lemma~\ref{jets} gives $\DN$ for $\E$, and Theorem~\ref{structure}
characterizes $\Om$ for $\E$. Thus \cite[Theorems~3--5]{V} yield
parts (i) and (ii).

For doubling weights the classification already follows from
\cite[Theorem~4.1]{D} and the classical theory, using the comparison
of exponents in Lemma~\ref{translate}.

In the next two examples we take $0\le p<q$ and $0\le a<b$.

\begin{example}\label{explicit}
For $\omega(t)=t^\alpha$ with $\alpha>0$, formula \eqref{count}
gives $N(s)=2\alpha s^{1+1/\alpha}/(\pi(\alpha+1))$. Therefore
\[
 -\log d_n(U_{q,b},U_{p,a})\sim
 \left(\frac{\pi(\alpha+1)}{2\alpha}\,(q-p)n\right)^{\alpha/(\alpha+1)}
 (b-a)^{1/(\alpha+1)}.
\]
For $\alpha=1$ the leading term is $\sqrt{\pi(q-p)(b-a)n}$,
which reduces to $(q-p)\sqrt{\pi n}$ on the diagonal.
\end{example}

\begin{example}\label{rapid}
For $\omega_\theta(t)=e^{t^\theta}-1$, $0<\theta<1$, the inequality
$(t+u)^\theta\le t^\theta+u^\theta$ gives $\Ainfty$, while
$\omega_\theta(2t)/\omega_\theta(t)\to\infty$.
Since $\omega_\theta^{-1}(s)=(\log(1+s))^{1/\theta}$,
integration in \eqref{count} gives
\[
 N(s)\sim(2/\pi)s(\log s)^{1/\theta},\qquad
 \lambda_n\sim\frac{\pi n}{2(\log n)^{1/\theta}} .
\]
Here the first equivalence follows by differentiation of the two
comparison functions, and the second uses $\log n\sim\log\lambda_n$.
Similarly, writing $\beta=\beta_{\omega_\theta}(n)$ in \eqref{beta},
we obtain $n=\beta(\log(1+\beta))^{1/\theta}$ and hence
$\beta_{\omega_\theta}(n)\sim n/(\log n)^{1/\theta}$.
Since $\log(cn)\sim\log n$ for every fixed $c>0$,
Theorems~\ref{width} and \ref{structure} yield
\[
 -\log d_n(U_{q,b},U_{p,a})\sim\frac{\pi(q-p)n}{2(\log n)^{1/\theta}},
 \qquad
 E_{\omega_\theta}\simeq
 \La\left(\left(\frac{n}{(\log(1+n))^{1/\theta}}\right)_{n\ge1}\right).
\]
Here the leading term is independent of $b-a$.
These spaces are pairwise nonisomorphic by Theorem~\ref{emb}.
For $0<\theta<\tau<1$, $E_{\omega_\tau}$ is isomorphic to a
complemented subspace of $E_{\omega_\theta}$, and there is no
topological embedding in the reverse direction.
\end{example}

\begin{example}\label{separation}
We construct two spaces of equal diametral dimension such that
$\E$ embeds into $E_\nu$ but is isomorphic neither to a quotient
nor to a complemented subspace of $E_\nu$. Put
\[
 \nu(t)=e^{\sqrt t}-1,\qquad
 \omega(t)=t+\sum_{j=1}^\infty e^{2^j}\min(1,(t-4^j)_+).
\]
The sum is locally finite. The weight $\omega$ is continuous and
strictly increasing. For $4^j\le t<4^{j+1}$ and $j\ge2$,
\[
       e^{2^{j-1}}\le\omega(t)\le t+j e^{2^j}.
\]
It follows that $\nu(t/16)\le\omega(t)\le C\nu(4t)$ for large $t$.
In particular $\omega$ satisfies \eqref{subexp}, and we have
$\nu\preceq\omega$ and $\omega\preceq\nu$.
Hence $\bw(n)\asymp\beta_\nu(n)$ by Lemma~\ref{translate}, so
$\Delta(\E)=\Delta(E_\nu)$ by Theorem~\ref{width}.

The weight $\nu$ satisfies $\Ainfty$ by Example~\ref{rapid}.
On the other hand,
\[
 \frac{\omega(4^j+1)}{1+\omega(4^j)}
 \ \ge\ \frac{e^{2^j}}{1+4^j+(j-1)e^{2^{j-1}}}
 \ \longrightarrow\ \infty .
\]
Thus $\omega$ fails \eqref{A} already for $u=1$.
By Theorem~\ref{structure}, $E_\nu$ has $\Om$ and $\E$ does not.
Theorem~\ref{emb}(i) gives the embedding, and part~(ii) rules out
both a quotient representation and a complemented embedding.
\end{example}

\section*{Statements and declarations}

\noindent\textbf{Research methods.} In December 2026 the author used ChatGPT (OpenAI) to
explore proof strategies, refine statements and draft and check proofs.
This work included the width estimates in Theorem~\ref{width}, the
construction of separated real nodes in Section~\ref{zeros}, the
proof of Corollary~\ref{sampling} and the criteria in
Theorem~\ref{emb}. The author also used ChatGPT to search the
literature, compare results with earlier work and check references.
The author directed the investigation, defined its scope and
selected the results and arguments for inclusion.

\medskip
\noindent\textbf{AI use declaration.} In addition to the research uses described above, the author used
ChatGPT to draft and revise the English text and to prepare the
\LaTeX{} source. The author takes full responsibility for the
mathematical arguments, the citations and the final text.

\medskip
\noindent\textbf{Funding.} The author received no specific funding for this research.

\smallskip
\noindent\textbf{Data availability.} No datasets were generated or analyzed in this study.

\section*{Conflict of interest}
On behalf of all authors, the corresponding author states that there is no conflict of interest.

\end{document}